\documentclass[11pt,a4paper]{article}
\usepackage[T1]{fontenc}
\usepackage[utf8]{inputenc}
\usepackage{lmodern}
\usepackage[margin=25mm]{geometry}
\usepackage{amsmath,amssymb,amsthm,booktabs}
\usepackage{algorithm,algpseudocode}
\usepackage[authoryear,round]{natbib}
\usepackage{pgfplots}\pgfplotsset{compat=1.17}
\usepackage{xcolor}
\usepackage[skip=6pt]{caption}
\definecolor{linkteal}{HTML}{007366}
\usepackage[colorlinks=true,urlcolor=linkteal,linkcolor=linkteal,citecolor=linkteal]{hyperref}
\usepackage{orcidlink}
\newtheorem{proposition}{Proposition}

\newcommand{\archiveDOI}{10.5281/zenodo.25556254}
\newcommand{\archive}{\href{https://doi.org/\archiveDOI}{doi:\archiveDOI}}
\newcommand{\LBa}{3801} 
\newcommand{\LBb}{3679} 
\newcommand{\LBc}{3581} 
\newcommand{\LBd}{3681} 
\newcommand{\LBe}{3719} 
\title{Improved lower bounds for hard $50\times20$ Taillard\\ flow shop instances by decision search}
\author{Mohamed Karim Hajji\,\orcidlink{0009-0007-1735-3522}\\[3pt]
\small College of Engineering and Technology, American University of the Middle East,\\
\small Egaila 54200, Kuwait\\
\small \href{mailto:Mohammad.Hajji@aum.edu.kw}{Mohammad.Hajji@aum.edu.kw}}
\date{December 2026}
\begin{document}
\maketitle

\begin{abstract}
\noindent As of December 2026, five of the ten Taillard permutation flow shop instances with 50 jobs and 20 machines remain open. We improve the lower bounds reported in 1995 for all five. For an integer threshold $T$, a bidirectional branch-and-bound search either finds a schedule with makespan at most $T$ or proves a lower bound of $T+1$. The new bounds are \LBa{} for ta051, \LBb{} for ta054, \LBc{} for ta055, \LBd{} for ta059, and \LBe{} for ta060. They close 37.5\% to 52.4\% of the gaps to the best known makespans. A separate implementation and an independent public solver confirm initial gains of 5 to 14 units over the 1995 bounds. Our program establishes the final bounds using only the one-machine bound. On the three largest trees used to compare bounds, adding the two-machine bound over all 190 machine pairs eliminates less than 0.5\% of the nodes. Tree size grows by an average factor of 1.19 to 1.34 per unit increase in $T$. We use these rates to estimate the cost of proving optimality.
\end{abstract}

\section{Introduction}
In a permutation flow shop, $n$ jobs visit $m$ machines in the same order, and every machine processes the jobs in the same sequence. The objective is to find the sequence that minimizes the makespan. The problem is strongly NP-hard for three or more machines \citep{gjs}. \citet{taillard} introduced benchmark instances that include ten with 50 jobs and 20 machines, ta051 to ta060. \citet{mezmaz} solved ta056 on a computational grid. On a GPU supercomputer, \citet{gmys22} solved ta052, ta053, ta057, and ta058, exploring 42 to 339 trillion nodes per instance.

As of December 2026, ta051, ta054, ta055, ta059, and ta060 remain open. \citet{gmys22} spent 3,000 to 5,000 GPU hours on each without completing a proof. The upper bounds have improved, but the benchmark still lists the lower bounds communicated by Vaessens in 1995 \citep{taillardweb}. Neither \citet{gmys22} nor the compilation by \citet{brunner} reports higher values.

A depth-first search can explore much of the tree while a single unexplored node near the root keeps the global lower bound low. We instead choose an integer threshold $T$ below the best known makespan and ask whether any schedule has makespan at most $T$. Lowering $T$ allows earlier pruning. A negative answer proves a lower bound of $T+1$. \citet{klein} called this approach destructive improvement in project scheduling. \citet{gmys22} used it to raise lower bounds on flow shop instances with 100 and 200 jobs.

We raise the lower bounds of the five open instances by 23 to 44 units. We also examine how the choice of bound and threshold affects the size of the tree. The code and data are publicly available (\archive).

\section{Decision search}
Let $p_{rj}$ be the integer processing time of job $j$ on machine $r=1,\dots,m$. Following \citet{potts80}, a node fixes a prefix $\sigma_1$ and a suffix $\sigma_2$, leaving a set $U$ of free jobs. Let $f_r$ be the completion time of $\sigma_1$ on machine $r$ and $b_r$ the minimum time from the start of the first job of $\sigma_2$ on machine $r$ to the end of the schedule. Each quantity is zero if its sequence is empty.

If job $j$ immediately follows $\sigma_1$, its head $F_{rj}$ is its earliest start on machine $r$. If it immediately precedes $\sigma_2$, its tail $B_{rj}$ is the minimum time required after it finishes on machine $r$. These quantities satisfy
\begin{align}
F_{1j}&=f_1, & F_{rj}&=\max\{f_r,\;F_{r-1,j}+p_{r-1,j}\}, \label{eq:heads}\\
B_{mj}&=b_m, & B_{rj}&=\max\{b_r,\;B_{r+1,j}+p_{r+1,j}\}. \label{eq:tails}
\end{align}
Let $L_r=\sum_{j\in U}p_{rj}$, $R_r=\min_{j\in U}F_{rj}$, and $Q_r=\min_{j\in U}B_{rj}$. The one-machine bound is $\mathrm{LB1}=\max_r(R_r+L_r+Q_r)$ \citep{ignall,lomnicki}. Fixing job $j$ at either end replaces one of the two minima by the corresponding value for that job. Define
\begin{equation}
\lambda_j=\max_r\,(F_{rj}+L_r+Q_r),\qquad \mu_j=\max_r\,(R_r+L_r+B_{rj}).
\label{eq:cand}
\end{equation}
\begin{proposition}\label{prop:valid}
Every completion in which $j$ is the first free job has makespan at least $\lambda_j$. If $j$ is the last free job, the makespan is at least $\mu_j$. If $U=\{j\}$, both bounds equal the makespan of the unique completion.
\end{proposition}
\begin{proof}
If $j$ is first, machine $r$ starts the free jobs no earlier than $F_{rj}$ and needs at least $L_r$ time units to process them. If $k$ is last, at least $B_{rk}\ge Q_r$ time units follow. Taking the maximum over machines gives $\lambda_j$. The argument for $\mu_j$ is symmetric. If $U=\{j\}$, then $\lambda_j=\mu_j=\max_r(F_{rj}+p_{rj}+B_{rj})$. Expanding \eqref{eq:heads} and \eqref{eq:tails} gives $\max_{a\le c}(f_a+\sum_{r=a}^c p_{rj}+b_c)$, the length of the longest path through the schedule.
\end{proof}

Algorithm~\ref{alg:search} discards a node if its bound exceeds $T$ or if either end has no admissible candidate. Otherwise, it branches at the end with fewer candidates. \citet{carlier} also branched on the smaller of two such sets, a rule studied in detail by \citet{gmys20} under the name MinBranch.
\begin{algorithm}[!htb]
\caption{Decision search for a schedule of makespan at most $T$}\label{alg:search}
\begin{algorithmic}[1]
\Function{Search}{$\sigma_1,\sigma_2,U$}
\State \textbf{if} $U=\emptyset$ \textbf{then} report a schedule of makespan at most $T$ and stop
\State compute $F,B,R,Q,L$ and \textbf{return} if $R_r+L_r+Q_r>T$ for some $r$
\State $A\gets\{j\in U:\lambda_j\le T\}$,\quad $Z\gets\{j\in U:\mu_j\le T\}$
\State \textbf{if} $A=\emptyset$ or $Z=\emptyset$ \textbf{then return}
\If{$|A|<|Z|$, or $|A|=|Z|$ and $\sum_{j\in U}\lambda_j\ge\sum_{j\in U}\mu_j$}
  \State \textbf{for} $j\in A$ \textbf{do} \Call{Search}{$\sigma_1 j,\;\sigma_2,\;U\setminus\{j\}$}
\Else
  \State \textbf{for} $j\in Z$ \textbf{do} \Call{Search}{$\sigma_1,\;j\sigma_2,\;U\setminus\{j\}$}
\EndIf
\EndFunction
\end{algorithmic}
\end{algorithm}
\begin{proposition}\label{prop:cert}
For integer $T$, if {\normalfont\textsc{Search}}$(\emptyset,\emptyset,\{1,\dots,n\})$ terminates without reporting a schedule, the optimal makespan is at least $T+1$.
\end{proposition}
\begin{proof}
Suppose a schedule with makespan at most $T$ extends a visited node with $U\ne\emptyset$. The node passes the test in line~3. By Proposition~\ref{prop:valid}, the first free job of the schedule belongs to $A$ and the last to $Z$. Whichever end is chosen, the schedule extends one of the children. By induction from the root, the search must reach $U=\emptyset$ and report a schedule. If none is reported, every makespan exceeds $T$, and integrality gives the bound.
\end{proof}

The test for the last free job is exact, so every reported schedule meets the threshold. Our C++ implementation processes 16 or 32 jobs per vector instruction. It expands the root to a fixed depth and distributes the subtrees among threads. A node is counted each time \textsc{Search} is called, including nodes discarded by the tests in lines~3 and~5. With $T$ fixed, pruning requires no information from other threads. The node count of an exhausted tree is therefore reproducible across machines and thread counts.

\section{Computation and verification}
We generated the instances from the published seeds and reproduced the makespans of the best known schedules in \citet{brunner} for all five instances. For each of the ten instances in the class, we checked the search against complete enumeration on 100 random subproblems with six free jobs. In every case, the search found a schedule at the conditional optimum and none one unit below it.

We chose a moderate threshold for each instance and repeated the proof with two other programs. A separately written scalar implementation also uses the two-machine bound. We ran the public solver \texttt{pbb} \citep{pbb}, developed by \citet{gmys22}, in its multicore version with both bounds enabled and an initial upper bound of $T+1$. All three programs established the bounds in Table~\ref{tab:check}. The scalar code tests the two-machine bound before entering a node and does not count the nodes rejected at this stage, which explains its lower counts. We then increased $T$ in our program by one unit at a time, except for a final increase of three units on each instance to save computing time. These runs used Intel Xeon E5-2698 v3 processors, with our programs compiled by GCC 11 at optimization level O3.

\begin{table}[htbp]
\centering\small
\caption{Initial bounds established by three programs. The programs use different bounds and counting conventions. Core hours are elapsed time multiplied by the number of threads (12 for ta055 and 8 for the others).}\label{tab:check}
\begin{tabular}{@{}lrrrrr@{}}
\toprule
&&&Our program&Scalar code&\texttt{pbb}\\
\cmidrule(lr){4-4}\cmidrule(lr){5-5}\cmidrule(l){6-6}
Instance&$T$&LB&Nodes&Nodes&Core hours\\
\midrule
ta051 & 3777 & 3778 & 2,070,606,205 & 1,776,846,985 & 47.0 \\
ta054 & 3648 & 3649 & 1,203,996,299 & 1,023,337,506 & 31.1 \\
ta055 & 3560 & 3561 & 1,774,560,317 & 1,627,014,033 & 43.9 \\
ta059 & 3651 & 3652 & 981,183,680 & 871,800,447 & 19.9 \\
ta060 & 3700 & 3701 & 1,463,114,119 & 1,332,912,778 & 38.5 \\
\bottomrule
\end{tabular}
\end{table}

\section{Results}
\subsection{New lower bounds}
Table~\ref{tab:bounds} gives the highest lower bound proved for each instance. On ta054, the improvement closes more than half the 1995 gap. The smallest remaining gap is on ta055, at 29 units, or 0.80\% of the best known makespan. The 110 searches beyond the thresholds in Table~\ref{tab:check} took 796 core hours in total.

\begin{table}[htbp]
\centering\small\setlength{\tabcolsep}{4pt}
\caption{Lower bounds for the five open instances. UB denotes the best known makespan. The last two columns refer to the largest tree exhausted for each instance, using four threads.}\label{tab:bounds}
\begin{tabular*}{\linewidth}{@{\extracolsep{\fill}}lrrrrrrrrr@{}}
\toprule
&\multicolumn{3}{c}{Published}&\multicolumn{4}{c}{This paper}&\multicolumn{2}{c}{Largest tree}\\
\cmidrule(lr){2-4}\cmidrule(lr){5-8}\cmidrule(l){9-10}
Instance&LB&UB&Gap&LB&Gain&Gap&Closed (\%)&Nodes ($10^9$)&Time (s)\\
\midrule
ta051 & 3771 & 3846 & 75 & \textbf{\LBa} & 30 & 45 & 40.0 & 368.4 & 52,148\\
ta054 & 3635 & 3719 & 84 & \textbf{\LBb} & 44 & 40 & 52.4 & 216.1 & 30,946\\
ta055 & 3553 & 3610 & 57 & \textbf{\LBc} & 28 & 29 & 49.1 & 327.6 & 47,858\\
ta059 & 3645 & 3741 & 96 & \textbf{\LBd} & 36 & 60 & 37.5 & 296.7 & 41,961\\
ta060 & 3696 & 3755 & 59 & \textbf{\LBe} & 23 & 36 & 39.0 & 258.9 & 46,386\\
\bottomrule
\end{tabular*}
\end{table}

\subsection{Effect of the two-machine bound}
The two-machine bound (LB2) relaxes the problem to a pair of machines \citep{lageweg}. The rule of \citet{johnson}, extended to time lags by \citet{mitten}, solves this relaxation. LB2 can be tighter than LB1 but costs more to evaluate. We applied LB2 after the one-machine tests, using precomputed tables to evaluate each pair in ten lookups.

\begin{table}[htbp]
\centering\small
\caption{Additional pruning with 190 pairs and run times with 24 selected pairs. Times are medians of three runs on four cores of a 2.10\,GHz Intel Xeon.}\label{tab:lb2}
\begin{tabular*}{\linewidth}{@{\extracolsep{\fill}}lrrrrrr@{}}
\toprule
&&\multicolumn{3}{c}{Nodes}&\multicolumn{2}{c}{Time (s)}\\
\cmidrule(lr){3-5}\cmidrule(l){6-7}
Instance&$T$&LB1&+ LB2, 190 pairs&Reduction (\%)&LB1&+ LB2, 24 pairs\\
\midrule
ta054 & 3648 & 1,203,996,299 & 1,198,401,347 & 0.46 & 70.6 & 114.3 \\
ta055 & 3553 & 260,839,571 & 260,198,685 & 0.25 & 16.5 & 25.8 \\
ta055 & 3560 & 1,774,560,317 & 1,770,704,146 & 0.22 & 124.2 & 180.0 \\
\bottomrule
\end{tabular*}
\end{table}

On each of the three large trees in Table~\ref{tab:lb2}, testing all 190 pairs eliminated less than 0.5\% of the nodes. To reduce the cost, we ranked pairs by how often each was the first to reject a node in a preliminary run of up to 60,000 nodes. Even with the 24 highest-ranked pairs, the search took 45\% to 62\% longer than with LB1 alone. On ta055 at $T=3553$, one run with all 190 pairs took 128~s, compared with 16.5~s for LB1 alone.

At one lower threshold per instance, we also restricted both branching and candidate testing to the front of the schedule. LB2 then eliminated 34\% to 98.5\% of the nodes. Even with LB2, the forward search visited at least 54 times as many nodes as the two-sided search with LB1 alone at the same threshold. On ta056, \citet{gmys20} found that adding the two-machine bound reduced the node count by 5.7\% while increasing the solution time from 33 to 72 hours.

\subsection{Growth of the tree}
\begin{figure}[htbp]
\centering
\begin{tikzpicture}
\begin{semilogyaxis}[width=0.86\textwidth,height=7cm,xlabel={Threshold minus 1995 lower bound},ylabel={Nodes},
grid=major,grid style={gray!25},legend pos=south east,legend cell align=left,legend style={font=\footnotesize},
tick label style={font=\footnotesize},label style={font=\small},mark size=1.4pt,xmin=-38,xmax=48,ymin=1e4,ymax=1e12]
\draw[gray,dashed] (axis cs:0,1e4) -- (axis cs:0,1e12);
\addplot[blue!70!black,mark=o,mark options={solid}] coordinates {(-34,3.141e+05) (-30,7.384e+05) (-26,1.646e+06) (-22,3.262e+06) (-18,6.984e+06) (-14,1.516e+07) (-10,3.356e+07) (-6,7.034e+07) (-2,1.550e+08) (2,6.074e+08) (6,2.071e+09) (7,2.603e+09) (8,3.238e+09) (9,4.140e+09) (10,5.383e+09) (11,6.788e+09) (12,8.320e+09) (13,1.029e+10) (14,1.275e+10) (15,1.580e+10) (16,1.946e+10) (17,2.449e+10) (18,3.050e+10) (19,3.770e+10) (20,4.664e+10) (21,5.753e+10) (22,7.129e+10) (23,9.838e+10) (24,1.212e+11) (25,1.501e+11) (26,1.880e+11) (29,3.684e+11)};
\addlegendentry{ta051}
\addplot[red!75!black,mark=square,mark options={solid}] coordinates {(-27,7.216e+06) (-23,1.148e+07) (-19,1.842e+07) (-15,2.974e+07) (-11,4.838e+07) (-7,8.016e+07) (-3,1.330e+08) (1,2.299e+08) (5,3.867e+08) (9,6.888e+08) (13,1.204e+09) (14,1.385e+09) (15,1.598e+09) (16,1.859e+09) (17,2.144e+09) (18,2.477e+09) (19,2.861e+09) (20,3.305e+09) (21,3.843e+09) (22,4.465e+09) (23,5.194e+09) (24,6.058e+09) (25,7.051e+09) (26,8.245e+09) (27,9.586e+09) (28,1.118e+10) (29,1.305e+10) (30,1.522e+10) (31,1.778e+10) (32,2.111e+10) (33,2.482e+10) (34,2.912e+10) (35,3.463e+10) (36,4.119e+10) (37,4.885e+10) (38,5.790e+10) (39,8.373e+10) (40,1.058e+11) (43,2.161e+11)};
\addlegendentry{ta054}
\addplot[teal!80!black,mark=triangle,mark options={solid}] coordinates {(-33,1.230e+05) (-29,2.466e+05) (-25,4.341e+05) (-21,8.141e+05) (-17,1.434e+06) (-13,2.712e+06) (-9,7.181e+06) (-5,2.781e+07) (-1,1.938e+08) (3,5.248e+08) (7,1.775e+09) (8,2.254e+09) (9,3.030e+09) (10,4.258e+09) (11,5.593e+09) (12,7.506e+09) (13,9.715e+09) (14,1.224e+10) (15,1.551e+10) (16,1.983e+10) (17,2.531e+10) (18,3.280e+10) (19,4.254e+10) (20,5.539e+10) (21,7.006e+10) (22,8.957e+10) (23,1.171e+11) (24,1.513e+11) (27,3.276e+11)};
\addlegendentry{ta055}
\addplot[orange!85!black,mark=diamond,mark options={solid}] coordinates {(-34,1.069e+06) (-30,2.018e+06) (-26,3.753e+06) (-22,7.165e+06) (-18,1.381e+07) (-14,2.723e+07) (-10,5.369e+07) (-6,1.084e+08) (-2,2.233e+08) (2,4.692e+08) (6,9.812e+08) (7,1.183e+09) (8,1.435e+09) (9,1.731e+09) (10,2.091e+09) (11,2.531e+09) (12,3.066e+09) (13,3.729e+09) (14,4.523e+09) (15,5.485e+09) (16,6.654e+09) (17,8.100e+09) (18,9.813e+09) (19,1.202e+10) (20,1.464e+10) (21,1.784e+10) (22,2.166e+10) (23,2.635e+10) (24,3.203e+10) (25,3.937e+10) (26,4.812e+10) (27,5.841e+10) (28,7.183e+10) (29,8.776e+10) (30,1.077e+11) (31,1.319e+11) (32,1.613e+11) (35,2.967e+11)};
\addlegendentry{ta059}
\addplot[violet,mark=pentagon,mark options={solid}] coordinates {(-36,1.833e+04) (-32,3.671e+04) (-28,7.767e+04) (-24,1.834e+05) (-20,5.539e+05) (-16,2.188e+06) (-12,1.047e+07) (-8,4.293e+07) (-4,1.469e+08) (0,4.597e+08) (4,1.463e+09) (5,1.890e+09) (6,2.525e+09) (7,3.326e+09) (8,4.359e+09) (9,6.207e+09) (10,8.089e+09) (11,1.072e+10) (12,1.400e+10) (13,1.915e+10) (14,2.533e+10) (15,3.540e+10) (16,4.670e+10) (17,6.165e+10) (18,7.962e+10) (19,1.056e+11) (22,2.589e+11)};
\addlegendentry{ta060}
\end{semilogyaxis}
\end{tikzpicture}
\caption{Size of each exhausted tree. A point on or to the right of the dashed line improves the 1995 lower bound.}\label{fig:growth}
\end{figure}
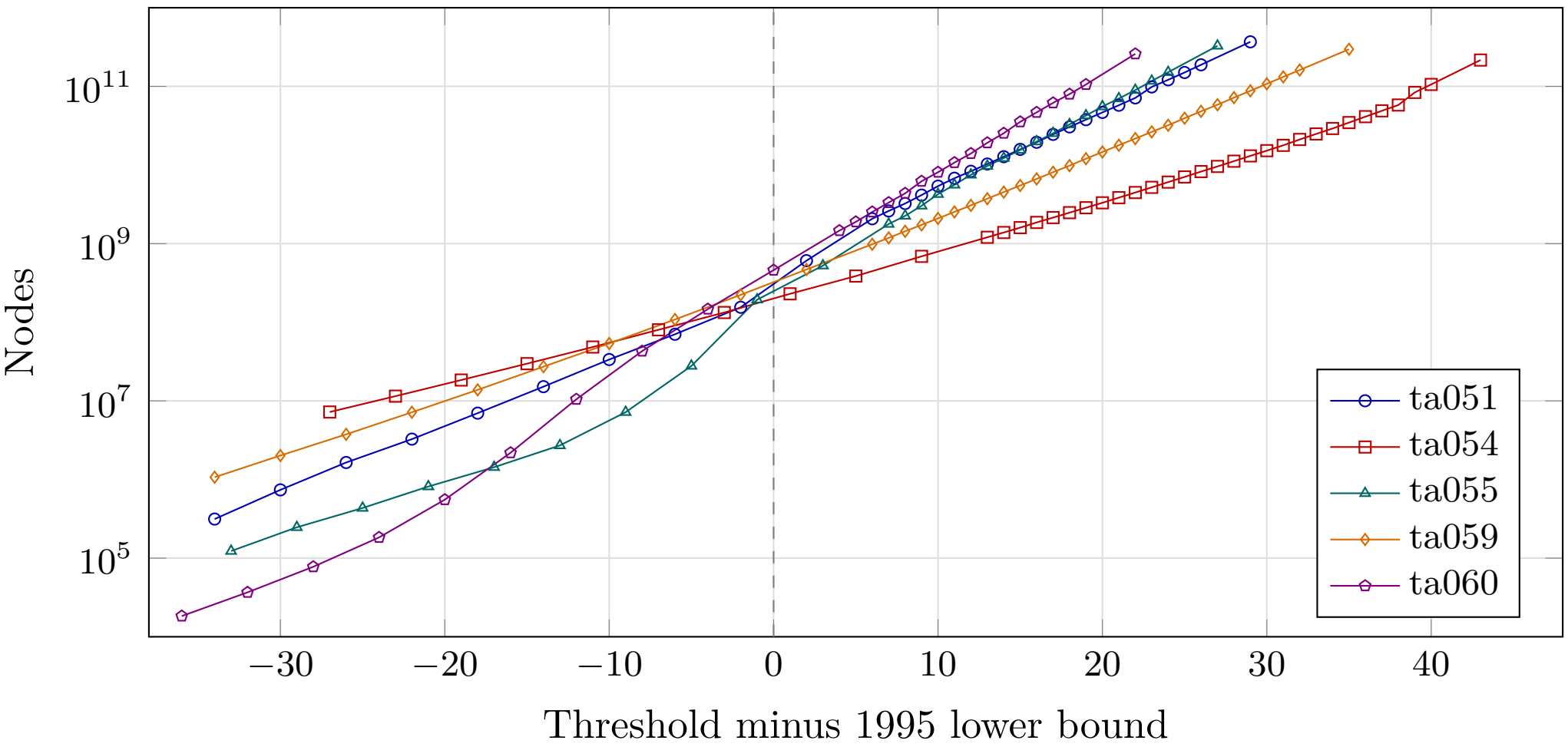

On a logarithmic scale, tree size grows nearly linearly with $T$ (Figure~\ref{fig:growth}). Let $N(T)$ denote the number of nodes visited. Over an interval from $a$ to $b$, the average growth factor per unit is $(N(b)/N(a))^{1/(b-a)}$. From the first threshold above each entry in Table~\ref{tab:check} to the final threshold, the factors are 1.25 for ta051, 1.19 for ta054, 1.30 for ta055, 1.22 for ta059, and 1.34 for ta060. Occasional jumps, such as the factor of 1.45 between $T=3673$ and $T=3674$ on ta054, occur when the branching end changes at nodes near the root.

If the best known makespan is optimal, exhausting the tree at $T=\mathrm{UB}-1$ proves optimality. We projected the node count at this threshold using the growth factors over the last three, five, and ten units of $T$. The estimates cluster around $6\times10^{14}$ nodes for ta055 and $6\times10^{16}$ for ta059. For ta051 and ta060, they range from $8\times10^{15}$ to $1.2\times10^{16}$. The projections for ta054 are more sensitive to the interval, ranging from $1\times10^{15}$ to $8\times10^{15}$. For comparison, the largest of the four trees completed by \citet{gmys22} had $3.4\times10^{14}$ nodes. All three intervals give the smallest projected tree for ta055 and the largest for ta059.

\section{Conclusion}
The lower bounds for ta051, ta054, ta055, ta059, and ta060 now stand at \LBa, \LBb, \LBc, \LBd, and \LBe, respectively. Targeting thresholds below the best known makespans allowed us to improve bounds that had stood since 1995. When the search tests candidates at both ends and chooses the branching end dynamically, the one-machine bound leaves little additional work for the two-machine bound to eliminate.

At the observed growth rates, a tenfold speedup would raise the threshold attainable in a fixed time by about 8 to 13 units. Exploiting dominance between partial schedules with the same set of free jobs could slow the growth of the tree.

\section*{Acknowledgments}
Calculations have been performed using the Phoenix High Performance Computing facility at the American University of the Middle East, Kuwait.

\section*{Declarations}
\noindent\textbf{Data availability:} The code, node counts for every exhausted tree, and instructions for reproducing the runs are available at \archive.\\
\textbf{Use of generative AI:} The author used Claude (Anthropic) to support programming and manuscript preparation. The author revised the content and takes full responsibility for it.

\bibliographystyle{elsarticle-harv}
\bibliography{references}
\end{document}